\documentclass[11pt,reqno]{amsart}
\usepackage{color}

\usepackage{amsmath}
\usepackage{amsfonts,amscd}
\usepackage{amssymb}
\usepackage{url}
\usepackage{hyperref}
\usepackage{float}

\usepackage[english]{babel}
\usepackage{booktabs}
\usepackage{tikz}

\theoremstyle{plain}
\newtheorem{theorem}                 {Theorem}[section]

\newtheorem{lemma}        [theorem]  {Lemma}
\newtheorem{proposition}  [theorem]  {Proposition}

\theoremstyle{definition}

\newtheorem{example}      [theorem]  {Example}

\newtheorem{definition}   [theorem]  {Definition}

\numberwithin{equation}{section}

\def \rn{{\mathbb R}}
\def \cn{{\mathbb C}}

\def \E{\mathcal E}
\def \F{\mathcal F}

\def \P{\mathcal P}

\def \nab#1#2{\hbox{$\nabla$\kern -.3em\lower 1.0 ex
		\hbox{$#1$}\kern -.1 em {$#2$}}}

\def \nab#1#2{\nabla_{#1}{#2}}

\def \ip #1#2{\langle #1,#2 \rangle}

\def \b{\mathfrak{b}}

\def \e{\mathfrak{e}}
\def \f{\mathfrak{f}}
\def \g{\mathfrak{g}}
\def \h{\mathfrak{h}}
\def \k{\mathfrak{k}}

\def \m{\mathfrak{m}}

\def \p{\mathfrak{p}}

\def \s{\mathfrak{s}}

\DeclareMathOperator{\Ad}{Ad}

\def\rank{\mathrm{rank}\,}

\def \SL2{\widetilde{\text{\bf SL}}_{2}(\rn)}

\def \SO#1{\text{\bf SO}(#1)}
\def \so#1{\mathfrak{so}(#1)}

\def \u#1{\mathfrak{u}(#1)}

\def \SU#1{\text{\bf SU}(#1)}
\def \su#1{\mathfrak{su}(#1)}

\def \Sp#1{\text{\bf Sp}(#1)}
\def \sp#1{\mathfrak{sp}(#1)}

\DeclareMathOperator{\Aut}{Aut}

\DeclareMathOperator{\Div}{div}

\numberwithin{equation}{section}

\allowdisplaybreaks

\begin{document}

	
	
\author{Sigmundur Gudmundsson}
\address{Mathematics, Faculty of Science\\
University of Lund\\
Box 118, Lund 221 00\\
Sweden}
\email{Sigmundur.Gudmundsson@math.lu.se}
	
\author{Thomas Jack Munn}
\address{Mathematics, Faculty of Science\\
University of Lund\\
Box 118, Lund 221 00\\
Sweden}
\email{Thomas.Munn@math.lu.se}

\title
[Harmonic Morphisms]
{Complex-valued Harmonic Morphisms on Isotropy Irreducible Homogeneous Spaces}


\begin{abstract}
We prove the existence of locally defined complex-valued harmonic morphisms from any isotropy irreducible Riemannian homogeneous space.  In the non-compact cases global solutions exist.  As a byproduct we yield the existence of local solutions on any Riemannian homogeneous space of positive curvature.
\end{abstract}

\maketitle

\section{Introduction and Main Result}
\label{section-introduction}

The study of minimal submanifolds of a given ambient space plays a central role in differential geometry.  This has a long, interesting history and has attracted the interests of profound mathematicians for many generations.  The famous Weierstrass-Enneper representation formula, for minimal surfaces in three-dimensional Euclidean space, brings {\it complex analysis} into play as a useful tool for the study of these beautiful objects.
\smallskip

This was later generalised to the study of minimal surfaces in much more general ambient manifolds via {\it harmonic conformal immersions}.  The next  result follows from the seminal paper \cite{Eel-Sam} of Eells and Sampson from 1964.  For this see also Proposition 3.5.1 of \cite{Bai-Woo-book}.

\begin{theorem}
	Let $\phi:(M^m,g)\to (N,h)$ be a smooth conformal map between Riemannian manifolds.  If $m=2$ then $\phi$ is harmonic if and only if the image is minimal in $(N,h)$.
\end{theorem}

This result has turned out to be very useful in the construction of minimal surfaces in Riemannian symmetric spaces of various types.  For this we refer to \cite{Cal},
\cite{Eel-Woo} and \cite{Uhl}, just to name a few.
\medskip

In their work \cite{Bai-Eel} from 1981, Baird and Eells have shown that complex-valued {\it harmonic morphisms} from Riemannian manifolds are useful tools for the study of minimal submanifolds of codimension two.

\begin{theorem}\label{theorem-Bai-Eel}\cite{Bai-Eel}
Let $\phi:(M,g)\to\cn$ be a complex-valued harmonic morphism from a Riemannian manifold.  Then every regular fibre of $\phi$ is a minimal submanifold of $(M,g)$ of codimension {\it two}.
\end{theorem}

This can be seen as dual to the above mentioned generalisation of the Weierstrass-Enneper representation. Harmonic morphisms are the much studied {\it horizontally conformal, harmonic maps}.  For an introduction to the general theory we recommened the book \cite{Bai-Woo-book}, by Baird and Wood, and the regularly updated online bibliography \cite{Gud-bib}.
\medskip

Harmonic morphisms between Riemannian manifolds are solutions to an over-determined non-linear system of partial differential equations.  For this reason they are difficult to find and there even exist simple Riemannian manifolds that do not carry any non-constant complex-valued solutions.

The best know case is the three-dimensional solvable Lie group $Sol$, see \cite{Bai-Woo-1}.  It was later shown that this actually belongs to a continuous family of three dimensional Lie groups not carrying any solutions, not even locally, see \cite{Gud-Sve-5}.  Further non-existence results were  later found by Nordstr\" om for Lie groups of any dimension higher than three, see \cite{Nor}.
\medskip

In this paper we prove several existence results concerning complex-valued harmonic morphisms from Riemannian homogeneous spaces.

\begin{theorem}\label{theorem-not-sperical pair}
Let $G$ be a compact group and $K$ be a reductive subgroup such that $(G,K)$ is not a spherical pair. If $G/K$ is equipped with a normal homogeneous metric then there exist locally defined complex-valued harmonic morphisms $\phi: G/K \to \cn$.
\end{theorem}

The following existence result follows from the works  \cite{Gud-Sve-4} of Gudmundsson and Svensson and \cite{Bur} of  Burstall.

\begin{theorem}\label{theorem-symmetric}\cite{Gud-Sve-4},\cite{Bur}
Let $(M,g)$ be an irreducible Riemannian symmetric space.  Then $M$ carries local complex-valued harmonic morphisms.  If $M$ is of non-compact type then global solutions exist.
\end{theorem}

In this article we generalise Theorem \ref{theorem-symmetric} and prove the following result.

\begin{theorem}\label{theorem-isotropy-irreducible}
Let $(M,g)$ be an isotropy irreducible Riemannian homogeneous space.  Then $M$ carries local complex-valued harmonic morphisms.  In the non-compact cases global solutions exist.
\end{theorem}

 In \cite{Gud-Sve-7}, Gudmundsson and Svensson prove the existence of local complex-valued harmonic morphisms on all Riemannian homogeneous spaces of {\it positive curvature} except the seven-dimensional Berger space $\Sp 2/\SU 2$.  In this paper we fill this gap and obtain the following result.

\begin{theorem}\label{theorem-positive-curvature}
Let $(M,g)$ be a Riemannian homogeneous space of positive curvature. Then $M$ admits local complex-valued harmonic morphisms.
\end{theorem}

\section{Harmonic Morphisms}
\label{section-harmonic-morphisms}

Let $M$ and $N$ be two manifolds of dimension $m$ and $n$,
respectively. Then a Riemannian metric $g$ on $M$ gives rise
to the notion of a Laplacian on $(M,g)$ and real-valued harmonic
functions $f:(M,g)\to\rn$. This can be generalized to the concept
of a harmonic map $\phi:(M,g)\to (N,h)$ between Riemannian
manifolds being a solution to a semi-linear system of partial
differential equations.

\begin{definition}
A map $\phi:(M,g)\to (N,h)$ between Riemannian manifolds is called a {\it harmonic morphism} if, for any harmonic function $f:U\to\rn$ defined on an open subset $U$ of $N$ with $\phi^{-1}(U)$ non-empty, the composition $f\circ\phi:\phi^{-1}(U)\to\rn$ is a harmonic function.
\end{definition}

The following characterization of harmonic morphisms between
Riemannian manifolds is due to Fuglede and Ishihara,
see \cite{Fug-1},\cite{Ish}.

\begin{theorem}\label{theorem-harmonic-morphisms}
A map $\phi:(M,g)\to (N,h)$ between Riemannian manifolds is a harmonic morphism if and only if it is a horizontally (weakly) conformal harmonic map.
\end{theorem}

It follows from Theorem \ref{theorem-harmonic-morphisms} that a complex-valued function $\phi:(M,g)\to\cn$ from a Riemannian manifold is a harmonic morphism if and only if 
it satisfies Laplace's equation $\tau(\phi)=0$ and its complex gradient $\nabla\phi$ fulfills the non-linear condition $g(\nabla\phi,\nabla\phi)=0$.

\section{Eigenfunctions and Eigenfamilies}
\label{section-eigenfunctions}

Let $(M,g)$ be an $m$-dimensional Riemannian manifold and $T^{\cn}M$ be the complexification of the tangent bundle $TM$ of $M$. We extend the metric $g$ to a complex bilinear form on $T^{\cn}M$.  Then the gradient $\nabla\phi$ of a complex-valued function $\phi:(M,g)\to\cn$ is a section of $T^{\cn}M$.  In this situation, we have the well-known complex linear {\it Laplace-Beltrami operator} (alt. {\it tension field}) $\tau$ on $(M,g)$.  In local coordinates this satisfies 
$$
\tau(\phi)=\Div (\nabla \phi)=\sum_{i,j=1}^m\frac{1}{\sqrt{|g|}} \frac{\partial}{\partial x_j}
\left(g^{ij}\, \sqrt{|g|}\, \frac{\partial \phi}{\partial x_i}\right).
$$
For two complex-valued functions $\phi,\psi:(M,g)\to\cn$ we have the following well-known fundamental relation
\begin{equation*}\label{equation-basic}
\tau(\phi\cdot \psi)=\tau(\phi)\cdot\psi +2\cdot\kappa(\phi,\psi)+\phi\cdot\tau(\psi),
\end{equation*}
where the symmetric complex bilinear {\it conformality operator} $\kappa$ is given by 
$$
\kappa(\phi,\psi)=g(\nabla \phi,\nabla \psi).
$$  
Locally this satisfies 
$$
\kappa(\phi,\psi)=\sum_{i,j=1}^mg^{ij}\cdot\frac{\partial\phi}{\partial x_i}\frac{\partial \psi}{\partial x_j}.
$$

The naming of the operator $\kappa$ comes from the fact that $\kappa (\phi,\phi)=0$ if and only if 
$$
\kappa (\phi,\phi)=|\nabla u|^2-|\nabla v|^2+2i\cdot  g(\nabla u,\nabla v)=0.
$$

\begin{definition}\cite{Gud-Sak-1}\label{definition-eigenfamily}
Let $(M,g)$ be a Riemannian manifold. Then a complex-valued function $\phi:M\to\cn$ is said to be a {\it $(\lambda,\mu)$-eigenfunction} if it is eigen both with respect to the Laplace-Beltrami operator $\tau$ and the conformality operator $\kappa$ i.e. there exist complex numbers $\lambda,\mu\in\cn$ such that 
$$
\tau(\phi)=\lambda\cdot\phi\ \ \text{and}\ \ \kappa(\phi,\phi)=\mu\cdot \phi^2.
$$	
A set $\E =\{\phi_i:M\to\cn\ |\ i\in I\}$ of complex-valued functions is said to be a {\it $(\lambda,\mu)$-eigenfamily} on $M$ if there exist complex numbers $\lambda,\mu\in\cn$ such that for all $\phi,\psi\in\E$ we have 
$$
\tau(\phi)=\lambda\cdot\phi\ \ \text{and}\ \ \kappa(\phi,\psi)=\mu\cdot \phi\,\psi.
$$ 
\end{definition}

Eigenfamilies were introduced as a way to produce complex-valued harmonic morphisms.

\begin{theorem}\cite{Gud-Sak-1}\label{Theorem-eigenfamily-HM}
Let $(M,g)$ be a semi-Riemannian manifold and 
$$
\E = \{ \phi_1,\dots,\phi_n\}
$$
be a finite eigenfamily of complex valued functions on $M$. If $P,Q: \cn^n \to \cn$ are linearly independent homogeneous polynomials of the same positive degree then the quotient
$$
\frac{P(\phi_1,\dots,\phi_n)}{Q(\phi_1,\dots,\phi_n)}
$$
is a non-constant harmonic morphism on the open and dense subset
$$ 
\{p \in M \mid Q(\phi_1(p),\dots,\phi_n(p)) \neq 0 \}.
$$
\end{theorem}

For the standard odd-dimensional round spheres we have the following eigenfamilies based on the classical real-valued spherical harmonics.

\begin{example}\cite{Gud-Mun-1}
\label{example-basic-sphere} 
Let $S^{2n-1}$ be the odd-dimensional unit sphere in the standard Euclidean space $\cn^{n}\cong\rn^{2n}$ and define $\phi_1,\dots,\phi_n:S^{2n-1}\to\cn$ by
$$
\phi_j:(z_1,\dots,z_{n})\mapsto \frac{z_j}{\sqrt{|z_1|^2+\cdots +|z_n|^2}}.
$$  
Then the tension field $\tau$ and the conformality operator $\kappa$ on $S^{2n-1}$ satisfy	
$$
\tau(\phi_j)=-\,(2n-1)\cdot\phi_j\ \ \text{and}\ \ \kappa(\phi_j,\phi_k)=-\,1\cdot \phi_j\,\phi_k.
$$
\end{example}

With the following result we show that a given eigenfamily $\E$ can be used to produce a large collection $\P_d(\E)$ of such objects.

\begin{theorem}\label{theorem-polynomials}\cite{Gha-Gud-5}
Let $(M,g)$ be a Riemannian manifold and the set of complex-valued functions  
$$
\E=\{\phi_i:M\to\cn\,|\,i=1,2,\dots,n\}
$$ 
be a finite eigenfamily i.e. there exist complex numbers $\lambda,\mu\in\cn$ such that for all $\phi,\psi\in\E$ 
$$
\tau(\phi)=\lambda\cdot\phi\ \ \text{and}\ \ \kappa(\phi,\psi)=\mu\cdot\phi\,\psi.
$$  
Then the set of complex homogeneous polynomials of degree $d$
$$
\P_d(\E)=\{P:M\to\cn\,|\, P\in\cn[\phi_1,\phi_2,\dots,\phi_n],\, P(\alpha\cdot\phi)=\alpha^d\cdot P(\phi),\, \alpha\in\cn\}
$$ 
is an eigenfamily on $M$ such that for all $P,Q\in\P_d(\E)$ we have
$$
\tau(P)=(d\,\lambda+d(d-1)\,\mu)\cdot P\ \ \text{and}\ \ \kappa(P,Q)=d^2\mu\cdot P\, Q.
$$
\end{theorem}

Furthermore, linear spaces of $(\lambda,\mu)$-eigenfunctions are in fact $(\lambda,\mu)$-eigen\-families.
\begin{lemma}\label{lemma-linear-family-kappa-eigen}
Let $(M,g)$ be a Riemannian manifold and
$$
\mathcal{L} = \{ \phi_i : (M,g) \to \cn | i \in I\}
$$
be a linear space of complex-valued $C^1$-functions on $M$. Let $\mu \in \cn$ such that $\kappa(\phi,\phi) = \mu \cdot \phi^2$ for all $\phi \in \mathcal{L}$. Then
$$ 
\kappa(\phi,\psi) = \mu \cdot \phi \psi
$$
for all $\phi,\psi \in \mathcal{L}$.
\end{lemma}
\begin{proof}
The result immediately follows from the polar identity for the symmetric bilinear form $\kappa$
$$ 
\kappa(\phi,\psi) = \tfrac{1}{4}( \kappa(\phi+\psi,\phi+\psi) - \kappa(\phi-\psi,\phi-\psi)).
$$
\end{proof}

\section{Homogeneous Riemannian fibrations}
\label{section-homogeneous-Riemannian-fibrations}

Let $G$ be a Lie group,  $K< H$ be proper compact subgroups of $G$
and $\k,\h,\g$ be their Lie algebras, respectively.  Then we have
the homogeneous fibration 
$$\pi:G/K\to G/H,\ \ \ \pi:aK\mapsto aH,
$$
with fibres diffeomorphic to $H/K$.  Let $\m$ be an
$\text{Ad}(H)$-invariant complement of $\h$ in $\g$ and $\p$ be an
$\text{Ad}(K)$-invariant complement of $\k$ in $\h$.
Then $\p\oplus\m$ is an $\text{Ad}(K)$-invariant complement of $\k$ in $\g$.

Let $<,>_{\m}$ be an $\text{Ad}(H)$-invariant scalar product
on $\m$ inducing a $G$-invariant Riemannian metric $g$ on $G/H$.
Further let $<,>_{\p}$ be an $\text{Ad}(K)$-invariant scalar product
on $\p$ defining a $H$-invariant Riemannian metric $\bar g$ on $H/K$.
Then the orthogonal sum 
$$<,>=<,>_{\m}+<,>_{\p}
$$ 
on $\m\oplus\p$ defines a $G$-invariant Riemannian metric $\hat g$ on $G/K$. For this
situation we have the following well-known result due to B\' erard-Bergery, see \cite{Ber} or \cite{Bes}.

\begin{proposition}\label{proposition:Bergery}
The homogeneous projection $\pi:(G/K,\hat g)\to (G/H,g)$ is a Riemannian submersion with totally geodesic fibres.
\end{proposition}

As an immediate consequence we have the following useful result.

\begin{proposition}\cite{Gud-Sve-7}\label{proposition-homo-lift}
Let $\pi:(G/K,\hat g)\to (G/H,g)$ be a homogeneous Riemannian fibration. Further let $\phi:(G/H,g)\to (N,h)$ be a map to a Riemannian manifold and $\hat\phi:(G/K,\hat g)\to(N,h)$ be the composition $\hat\phi=\phi\circ\pi$.  Then $\phi$ is a harmonic morphism if and only if $\hat\phi$ is a harmonic morphism.
\end{proposition}

\begin{proof}
The statement is an immediate consequence of Proposition 1.1 of \cite{Gud-4} and the fact that every Riemannian submersion with minimal fibres is a harmonic morphism.
\end{proof}

\begin{theorem}\label{theorem-homogeneous}
Let $\pi:(G/K,\hat g)\to (G/H,g)$ be a homogeneous Riemannian fibration.  If the base $G/H$ is a symmetric space then the homogeneous space $G/K$ admits local complex-valued harmonic morphisms.   If $G/H$ is of non-compact type then global solutions exist.
\end{theorem}

\begin{proof}
The statement is a direct consequence of Proposition \ref{proposition-homo-lift} and Theorem \ref{theorem-symmetric}.
\end{proof}

In connection with Theorem \ref{theorem-homogeneous}, we now present two examples that turn out to be useful later on.

\begin{example}
Equip the compact special orthogonal group $\SO 8$ with its standard bi-invariant Riemannian metric induced by the negative Killing form of the Lie algebra $\so 8$.  The special orthogonal $\SO 7$ sits naturally is $\SO 8$ containing the exceptional $G_2$ as a Lie subgroup.  The homogeneous space $\SO 8/G_2$ is non-symmetric non-strongly isotropy irreducible, see Table \ref{table-6}.  We then have a homogeneous  Riemannian fibration 
$$
\SO 8/G_2\to\SO 8/\SO 7,
$$ 
which is a harmonic morphism onto the symmetric space $\SO 8/\SO 7$. This is the seven-dimensional round sphere $S^7$ carrying a wide collection of local complex-valued harmonic morphisms.
\end{example}

\begin{example}\label{example-Ledger-Obata}	
Let $G$ be a compact Lie group with a bi-invariant metric inducing an $\Ad (G)$-invariant scalar product $q$ on the Lie algebra $\g$ of $G$.  On the product manifold $G\times G$ we have a free and transitive action of the triple product $\tilde G=G\times G\times G$ given by
$$
(z_1,x_1,y_1)(x_2,y_2)=(x_1x_2z_1^{-1},y_1y_2z_1^{-1}).
$$
The isotropy group is the diagonal $K=\{(g,g,g)|\ g\in G\}$ with  Lie algebra $\k=\{(X,X,X)|\ X\in\g\}$.  The resulting homogeneous space $M=\tilde G/K$ is diffeomorphic to $G\times G$ and is non-symmetric and non-strongly irreducible, see Table \ref{table-6}.
	
The subspace $\m=\{0\}\oplus\g\oplus\g$ of $\tilde\g=\g\oplus\g\oplus\g$  is an $\Ad (K)$-invariant complement of $\k$ and the restriction $\ip{}{}_{\m}$ of $q\oplus q\oplus q$ to  $\m$ induces a naturally reductive metric $g$ on the homogeneous manifold $\tilde G/K$. We now define
$$
\m_1=\{(0,X,-X)|\ X\in\g\},\ \m_2=\{(0,X,X)|\ X\in\g\}\ \text{and}\ \h=\k\oplus\m_2.
$$
Then $\h$ is a subalgebra of $\tilde\g$, $\tilde\g=\h\oplus\m_1$ is a reductive decomposition and $[\m_1,\m_1]\subset\h$.   Let $H$ be the connected subgroup of $\tilde G$ with Lie algebra $\h$.  Then the restriction $\ip{}{}_{\m_1}$ of $\ip{}{}_{\m}$ to $\m_1$ is an $\Ad (H)$-invariant scalar product inducing a Riemannian metric on $\tilde G/H$.  This shows that the non-symmetric isotropy irreducible homogeous space $\tilde G/K$ fibres over the symmetric $\tilde G/H$.
\end{example}

\section{Isotropy Irreducible Homogeneous Spaces}
\label{section-homogeneous-spaces}

Let $G$ be a Lie group with a closed Lie subgroup $K$ and $\g,\k$ be the corresponding Lie algebras.  Let $o=eK\in G/K$ and 
$$
\chi:K\to\Aut(T_oM)\cong\Aut(\g/\k)
$$ 
be the linear isotropy representation of $M=G/K$ given by 
$$
\chi(k)(X+\k)=\Ad(k)(X)+\k.
$$
The homogeneous space $M=G/K$ is said to be {\it isotropy irreducible} if the representation $\chi$ is irreducible.

Let $K_0$ be the identity component of the isotropy group $K$. The homogeneous space $M=G/K$ is said to be {\it strongly isotropy irreducible} if the restriction $\chi|_{K_0}$ of the representation $\chi$ to $K_0$ is irreducible.  Every strongly
isotropy irreducible homogeneous space $G/K$ is isotropy irreducible, though the converse is not true in general. Both notions coincide when $K$ is connected.
\smallskip

The Riemannian symmetric spaces were classified by Cartan in \cite{Car}, from 1926.  They are all strongly isotropy irreducible.  A non-compact isotropy irreducible homogeneous space $G/K$ is a symmetric space of non-compact type, see Proposition 7.46 of \cite{Bes}.  For this reason we will now focus our attention on the compact cases.
\smallskip

 The non-symmetric strongly isotropy irreducible homogeneous spaces were classified independently by Manturov \cite{Man} in 1961, by Wolf \cite{Wol-1} in 1968, and by M. Kr\" amer \cite{Kra} in 1975.  Both the classifications of Manturov and Wolf contain some omissions but the classification of Kr\" amer is complete.  The compact non-symmetric strongly isotropy irreducible spaces  are all listed in Tables 1\,-\,4 in our Section \ref{section-strongly-irreducible}.

 \section{Representation Theory and $(\lambda,\mu)$-eigenfunctions}
 \label{section-Representation-Theory} 
Let $G$ be a compact Lie group with a bi-invariant metric. The Peter-Weyl theorem states that set of square integrable functions $L^2(G)$ on $G$ has the orthogonal decomposition
$$ 
L^2(G) = \bigoplus_\omega V_\omega \otimes V_\omega^*.
$$
Here we sum over the space of all analytically integral dominant weights $\omega$ and $V_\omega$ is the irreducible unitary representation with highest weight $\omega$. 

For any fixed $\omega$, the space  $V_\omega \otimes V_\omega^*$ is identified with the space of \emph{matrix coefficient functions} of $V_\omega$. 
Since the metric is bi-invariant the Laplace-Beltrami operator will be a scalar multiple of the Casimir element. It then follows from Schur's lemma that every matrix coefficient function, on an irreducible representation $V_\omega$, will be a Laplace-Beltrami eigenfunction with common eigenvalue  
$$
c_\omega=|\omega|^2+2\langle \omega,\delta \rangle
$$
proportional to the Casimir element on $V_\omega$. Here $\delta$ is half the sum of the positive roots. 

Interested readers can consult any text on the representation theory of compact Lie groups, for example \cite{Knapp-Book}.  The key point of the above is that the \emph{matrix coefficient functions on irreducible representations are Laplace-Beltrami eigenfunctions}.

Now we will only consider matrix coefficient functions of the form
$$
f_{v,w}(g) = \langle v, g \cdot w \rangle
$$
on some irreducible representation $V_\omega$. Since $f_{v,w}$ is a Laplace-Beltrami eigenfunction by construction, it follows from the product rule 
$$
\tau(f^2_{v,w}) = 2\, \tau(f_{v,w}) \cdot f_{v,w} + 2\, \kappa(f_{v,w},f_{v,w})
$$
that $f_{v,w}$ is a $(\lambda,\mu)$-eigenfunction if and only if $f_{v,w}^2$ is also a Laplace-Beltrami eigenfunction.
In general  
$$ 
f_{v,w}^2(g) = \langle v, g \cdot w\rangle^2 = \langle v \otimes v, g \cdot (w \otimes w) \rangle
$$
is matrix coefficient function on the representation of symmetric square representation $Sym^2(V)$. This is not necessarily irreducible and so $f^2_{v,w}$ will not always be a $(\lambda,\mu)$-eigenfunction.

\begin{lemma}[\cite{Rie-Thesis}]\label{lemma-highest-weight-eigenfunction}
Let $V_\omega$ be an irreducible unitary representation of a compact Lie group $G$ equipped with a bi-invariant metric and $\hat v \in V_\omega$ be a highest weight vector.  Then the matrix coefficient function
$$ 
f_{\hat v, w}(g) = \langle \hat v, g \cdot w\rangle
$$
is a $(\lambda,\mu)$-eigenfunction for any $w \in V_\omega$.
\end{lemma}
\begin{proof}
Since $\hat v$ is a highest weight vector of $V_\omega$, its tensor square $\hat v \otimes \hat v$ is contained in the irreducible representation $V_{2\omega} \subset V_\omega \otimes V_\omega$. Thus
$$ 
f_{ \hat v,w}^2(g) = \langle  \hat v \otimes \hat v,g \cdot (w \otimes w) \rangle
$$
is a matrix coefficient function on $V_{2\omega}$ and so $f_{\hat v,w}$ is a $(\lambda,\mu)$-eigenfunction for any vector $w \in V_{\omega}$.
\end{proof}

If we now consider a normal homogeneous space $G/K$ then if $w$ is a $K$-fixed vector then $f_{\hat v,w}$ descends to a $(\lambda,\mu)$-eigenfunction on $G/K$. The converse holds as well and we can identify 
$$
L^2(G/K) = \bigoplus_\omega V_\omega \otimes (V_\omega^K)^*,
$$
where $V_\omega^K$ is the $K$-invariant subspace of $V_\omega$.

\section{Eigenfamilies on non-Spherical Compact Homogeneous spaces}
\label{section-Gelfand-Spherical-Pairs}
In this section we use the method of eigenfamilies to construct harmonic morphisms on homogeneous spaces $G/K$ where $(G,K)$ are not \emph{spherical pairs}. For details about the preliminary results we refer to the book \cite{Wolf-book} by Wolf, or \cite{Kra}.

\begin{definition}
Let $G$ be a compact Lie group, $K$ be a closed subgroup of $G$ and $G/K$ be a homogeneous space. We say that $(G,K)$ is a \emph{spherical pair} if the left-regular representation of $G$ on $L^2(G/K)$ is multiplicity free.
\end{definition}
Since we have the decomposition 
$$ 
L^2(G/K) = \bigoplus_\omega V_\omega \otimes (V_\omega^K)^*,
$$
$V_\omega$ appears with multiplicity $\dim V_\omega^K$, so $L^2(G/K)$ is multiplicity free exactly when $V^K_\omega$ has dimension at most $1$ for every irreducible $V_\omega$.
\medskip

We have now developed the tools we need for the proof of Theorem \ref{theorem-not-sperical pair}

\begin{proof}
Since $(G,K)$ is \emph{not} a spherical pair there exists some irreducible unitary representation $V_\lambda$ of $G$ with $\dim V_\lambda^K \geq 2$. Fix a Borel subalgebra $\b$ of $G$ and let $\hat v\in V$ be the highest weight vector with respect to $\b$. Then we can define the linear family of functions
$$
\F= \{ f_k (gK) = \langle \hat v , g \cdot k \rangle \mid k \in V^K_\lambda \}.
$$
Each such function $f_k$ is a $(\lambda,\mu)$-eigenfunction by Lemma \ref{lemma-highest-weight-eigenfunction} and the linear family $\F$ is a $(\lambda,\mu)$-eigenfamily, by Lemma \ref{lemma-linear-family-kappa-eigen}, of dimension at least 2. Finally we can apply Theorem \ref{Theorem-eigenfamily-HM} to obtain non-constant harmonic morphisms of the form ${f_{k_1}}/{f_{k_2}}$ for linearly independent vectors $k_1,k_2 \in V_\omega^K$.
\end{proof}

Kr\" amer proved the following useful necessary condition relating the dimension of $K$ with the rank and dimension of $G$.
\begin{theorem}[\cite{Kra}]
Let $G$ be a semisimple Lie group and $K$ be a connected subgroup. If $(G,K)$ is a spherical pair then 
$$
2 \cdot \dim K \geq \dim G - \rank G.
$$
\end{theorem}
\medskip

\begin{proof}[Proof of Theorem \ref{theorem-isotropy-irreducible}]
In Sections \ref{section-strongly-irreducible} and \ref{section-non-strongly-irreducible} we list all the de Rham irreducible, non-symmetric and isotropy irreducible Riemannian homogeneous spaces $G/K$.  In each case we either show that 
$$
\omega(\g/\k)=2\cdot \dim \k+\rank \g-\dim \g 
$$
is negative or find a subgroup $H$ of $G$ such that $K<H<G$ and then existence is secured by Theorems \ref{theorem-not-sperical pair} and \ref{theorem-homogeneous}, respectively.
\end{proof}

\begin{proof}[Proof of Theorem \ref{theorem-positive-curvature}]
The missing case $\Sp 2/\SU 2$ of Theorem 1.1 of \cite{Gud-Sve-7} can be found as number 24 in our Table \ref{table-3}.
\end{proof}
\newpage 

\section{Non-Symmetric Strongly Irreducible $G/K$}
\label{section-strongly-irreducible}

In this section we list the de Rham irreducible, non-symmetric, strongly irreducible homogeneous spaces.  Our Tables 1, 2, 3 and 4 are based on Chapter 7 of the classical work \cite{Bes} by Besse.  See Tables 5 and 6 on page 203 therein.

\begin{table}[H]
\begin{center}
\begin{tabular}{|c||c|c|c|c|c|}
\hline
no. & $\g$ & $\k$ & cond. & $\h$ & $\omega(\g/\k)$ \\
\hline\hline
1  &$\su{\frac {n(n-1)}2}$ & $\su n$ & $n\ge 5$ & & $\omega_1<0$ \\
\hline
2 & $\su{\frac {n(n+1)}2}$ & $\su n$ & $n\ge 3$ & & $\omega_2<0$\\
\hline
3 & $\su{pq}$ & $\su p\oplus\su q$ & $q\ge p\ge 2$ & & $\omega_3<0$ \\
 & & $p+q\neq 4$ & & & \\
 \hline
4 &$\so{n^2-1}$ & $\su n$ & $n\ge 3$ & & $\omega_4<0$\\
\hline
5 &$\su{\frac {n(n-1)}2}$ & $\so n$ & $n\ge 7$ & & $\omega_5<0$\\
\hline
6 &$\so{\frac {(n-1)(n+2)}2}$ & $\so {n}$ & $n\ge 5$ & & $\omega_6<0$ \\
\hline
7 &$\so{(n-1)(2n+1)}$ & $\sp{n}$ & $n\ge 3$ & & $\omega_7<0$ \\
\hline
8 &$\so{n(2n+1)}$ & $\sp{n}$ & $n\ge 2$ & & $\omega_8<0$ \\
\hline
9a &$ \so{8}$ & $\sp{1}\oplus \sp{2}$ &  & $\h=\k$ & $+2$ \\
\hline
9b &$ \so{4n}$ & $\sp{1}\oplus \sp{n}$ & $n\ge 3$ & & $\omega_9<0$ \\
\hline

10 &$\sp{n}$ & $\sp{1} \oplus \so{n} $ & $n\ge 3$ & & $\omega_{10}<0$ \\
\hline
\end{tabular}
\bigskip
\caption{Infinite families of strongly irreducible $G/K$.}
\label{table-1}
\end{center}
\end{table}
\vskip -1cm

$$
\omega_1 = -\frac{(n - 1)(n - 4)(n + 2)(n + 1)}4,\ \omega_2 = -\frac{(n - 1)(n - 2)(n + 4)(n + 1))}4,
$$
$$
\omega_3 = -(q^2 - 2)(p^2 - 2) + pq,\ \omega_4 = \frac{7n^2}2 - 4 + \lfloor{\frac{n^2+1}2}\rfloor - \frac{n^4}2,
$$
$$
\omega_5 = -\frac{n(n - 1)(n + 2)(n - 3)}4,\ 
\omega_6 = -\frac{(n - 1)(n - 2)(n + 4)(n + 1)}4,
$$
$$
\omega_7 = \frac{13n^2+n}2 + \lfloor{\frac{(n - 1)(2n + 1)}2}\rfloor - 2n^4 + 2n^3 - 1,
$$
$$
\omega_8 = \frac{9n^2+5n}2 + \lfloor{\frac{n(2n + 1)}2}\rfloor - 2n^4 - 2n^3,
$$
$$
\omega_9 = -4n^2 + \lfloor{2n}\rfloor + 4n + 6,\ \omega_{10} = -n^2 - n + 6.
$$
\newpage

\begin{table}[H]
\begin{center}
\begin{tabular}{|c||c|c|c|c|}
\hline
no. & $\g$       & $\k$      & $\h$ & $\omega(\g/\k)$ \\
\hline\hline
11 & $\su{16}$  & $\so{10}$ &      & -150  \\
\hline
12 & $\su{27}$  & $\e_6$    &      & -546  \\
\hline
13 & $\so 7$    & $\g_2$  &  $\h=\k$ & +10 \\
\hline
14 & $\so{14}$  & $\g_2$    &      & -56  \\
\hline
15 & $\so{16}$  & $\so 9$   &      & -40  \\
\hline
16 & $\so{26}$  & $\f_4$    &      & -208  \\
\hline
17 & $\so{42}$  & $\sp 4$   &      & -768  \\
\hline
18 & $\so{52}$  & $\f_4$    &      & -1196  \\
\hline
19 & $\so{70}$  & $\su{8}$  &      & -2254 \\
\hline
20 & $\so{78}$  & $\e_6$   &      & -2808  \\
\hline
21 & $\so{128}$ & $\so{16}$&      & -7824  \\
\hline
\end{tabular}
\bigskip
\caption{Single strongly irreducible $G/K$ - I.}
\label{table-2}
	\end{center}
\end{table}

\begin{table}[H]
\begin{center}
\begin{tabular}{|c||c|c|c|c|c|}
\hline
no. & $\g$        & $\k$      & $\h$ & $\omega(\g/\k)$ \\
\hline\hline
22 & $\so{133}$  & $\e_7$ &      & -8446 \\
\hline
23 & $\so{248}$  & $\e_8$ &      & -30008 \\
\hline
24 & $\sp 2$    & $\su 2$    &      & -2 \\
\hline
25 & $\sp{7}$  & $\su 6$    &      & -28 \\
\hline
26 & $\sp{10}$  & $\so {12}$   &      & -68 \\
\hline
27 & $\sp{16}$  & $\sp 3$    &      & -470 \\
\hline
28 & $\sp{28}$  & $\e_7$   &      & -1302 \\
\hline
29 & $\g_2$  & $\su 3$    & $\h=\k$ & +4 \\
\hline
30 & $\g_2$  & $\so 3$  &      & -6 \\
\hline
31 & $\f_4$  & $2\cdot\su 3$    &      & -16 \\
\hline
32 & $\f_4$ & $\g_2\oplus\su 2$ &      & -14 \\
\hline
\end{tabular}
\bigskip
\caption{Single strongly irreducible $G/K$ - II.}
\label{table-3}
\end{center}
\end{table}

\newpage

\begin{table}[H]
\begin{center}
\begin{tabular}{|c||c|c|c|c|}
\hline
no. & $\g$ & $\k$ & $\h$ & $\omega(\g/\k)$ \\
\hline\hline
33 & $\e_6$ & $\su 3$  & & -56\\
\hline
34 & $\e_6$ & $3\cdot \su 3$ & & -24\\
\hline
35 & $\e_6$ & $\g_2$ & & -44\\
\hline
36 & $\e_6$ & $\g_2\oplus\su 3$ & & -28\\
\hline
37 & $\e_7$ & $\su 3$  & & -110\\
\hline
38 & $\e_7$ & $\su 6\oplus\su 3$  & & -40 \\
\hline
39 & $\e_7$ & $\g_2\oplus\sp 3$  & & -56\\
\hline
40 & $\e_7$ & $\f_4\oplus\su 2$  & & -16\\
\hline
41 & $\e_8$ & $\su 9$  & & -80\\
\hline
42 & $\e_8$ & $\f_4\oplus\g_2$  & &-108 \\
\hline
43 & $\e_8$ & $\e_6\oplus\su 3$  & & -68\\
\hline
\end{tabular}
\bigskip
\caption{Single strongly irreducible $G/K$ - III.}
\label{table-4}
\end{center}
\end{table}

\newpage

\section{Non-Symmetric Non-Strongly Irreducible $G/K$}
\label{section-non-strongly-irreducible}

In this section we list the de Rham irreducible, non-symmetric, non-strongly irreducible homogeneous spaces.  Our Tables 5 and 6 are based on the work \cite{Wan-Zil} by Wang and Ziller.

\small{
\begin{table}[H]
\begin{center}
\begin{tabular}{|c||c|c|c|c|}
\hline
no. &$\g$ & $\k$ & $\h$ & $\omega(\g/\k)$ \\
\hline\hline
44 & $\g$  & $\k$   & $(\g,\h)$ & \\
  & compact, simple, &  & symmetric&  \\
  & same length & Cartan subalgebra & pairs  &  \\
  & roots &  &  &  \\
\hline
44a & $\su 2$  & $\u 1$ & $\h=\k$ &  $0$ \\
\hline
44b & $\su n$  & $(n-1)\cdot\u 1$   &  &  $\omega_{44b}<0$ \\
  & $n\ge 3$ & & & \\
\hline
44c & $\so {2n}$  & $n\cdot\u 1$   &  &  $\omega_{44c}<0$ \\
& $n\ge 3$ & & & \\
\hline
44d & $\e_6$  & $6\cdot\u 1$   &  &  $-60$ \\
\hline
44e & $\e_7$  & $7\cdot\u 1$   &  &  $-112$ \\
\hline
44f & $\e_8$  & $8\cdot\u 1$   &  &  $-224$ \\
\hline
45 & $\su{nk}$ & $\s (\u k\oplus\cdots\oplus\u k)$ & several sym & $\omega_{45}<0$\\
 & $n\ge 3,k\ge 2$& $n$ factors & pairs $(\g,\h)$ & \\
\hline
46 & $\so{nk}$ & $\so k\oplus\cdots\oplus\so k$ & several sym & $\omega_{46}<0$\\
 & $n\ge 3,k\ge 3$ even & $n$ factors & pairs $(\g,\h)$ & \\
\hline
47a & $\sp{3}$ & $3\cdot \sp 1$ & $\sp 1\oplus\sp 2$ & $0$\\
\hline
47b & $\sp{nk}$ & $\sp k\oplus\cdots\oplus\sp k$ & several sym & $\omega_{47}<0$\\
 & $n\ge 3,k\ge 1$ & $n$ factors & pairs $(\g,\h)$ & $(n,k)\neq(3,1)$\\
\hline
48 & $\f_4$ & $\so 8$  & $\so 9$ & +8 \\
\hline
49 & $\e_6$ & $\so 8\oplus\u 1\oplus\u 1$ & $\so{10}\oplus\u 1$ & -12\\
\hline
50 &$\e_7$ & $\so 8\oplus 3\cdot\su 2$  & $\so {12}\oplus\su 2$ & -52\\
\hline
51 &$\e_7$ & $7\cdot\su 2$ & $\so {12}\oplus\su 2$ & -84\\
\hline
52 &$\e_8$ & $\su 5\oplus\su 5$ & none & -144\\
 & &  maximal subalgebra &  & \\
\hline
53 &$\e_8$ & $\so 8\oplus\so 8$ & $\so {16}$ & -128\\
\hline
54 &$\e_8$ & $4\cdot\su 3$ & $\e_6\oplus\su 3$ & -176\\
\hline
55 & $\e_8$ & $8\cdot\su 2$ & $\so {16}$ & -192\\
\hline
\end{tabular}
\medskip
\caption{Non-strongly irreducible $G/K$ - I}
\label{table-5}
\end{center}
\end{table}
}
\vskip -1cm

$$\omega_{44b} = -(n-1)(n-2),\ \ 
\omega_{44c} = -2n(n-2),\ \ 
\omega_{45} = -2 - (n-2)nk^2 + nk,
$$
$$
\omega_{46} = \lfloor{\frac{nk}2}\rfloor - \frac{(n-2)nk^2}2 - \frac{nk}2,\ \ \omega_{47} = -2((n - 2)k-1)kn.
$$

\newpage

\begin{table}[H]
\begin{center}
\begin{tabular}{|c||c|c|c|c|}
\hline
no. &$\g$ & $\k$ & $\h$ & $\omega(\g/\k)$ \\
\hline\hline
56 & $\so{nk}$ & $\so k\oplus\cdots\oplus\so k$ & several sym & $\omega_{56}<0$\\
  & $n\ge 3,k\ge 3$ odd & $n$ factors & pairs $(\g,\h)$ &  \\
\hline
57(a) & $\so{4}$ & $\so 2\oplus\so 2$ & $\h=\k$ & 0 \\
\hline
57(b) & $\so{n^2}$ & $\so n\oplus\so n$ & & $\omega_{57}<0$ \\
& $n\ge 3 $ & & & \\
\hline
58 & $\so{4n^2}$ & $\sp n\oplus\sp n$ & & $\omega_{58}<0$ \\
 & $n\ge 2$ & & & \\
\hline
59a &$\k\oplus\cdots\oplus\k$ & $\Delta \k$  & Example \ref{example-Ledger-Obata}  & $0$ \\
& $3$ factors & $\k =\su2$ & &  \\
\hline
59b &$\k\oplus\cdots\oplus\k$ & $\Delta \k$  & &  \\
 & $n$ factors, $n\ge 3$ & $\dim\k =d$ & & $\omega_{59}<0$ \\
 & $\k$ compact, simple  & $\rank\k = r$ & & \\
\hline
60 & $\g$ compact, simple & $\{e\}$  & $\{e\}$ & $\omega_{60}<0$\\
\hline
61 & $\so 8$ & $\g_2$ & $\so 7$ & +4\\
\hline
62 & $\e_7$ & $\so 8$ & $\su 8$ & -70\\
\hline
\end{tabular}
\bigskip
\caption{Non-strongly irreducible $G/K$ - II}
\label{table-6}
\end{center}
\end{table}
\vskip -1cm

$$
\omega_{56}= \lfloor {\frac {n\,k}2}\rfloor - \frac{(n-2)nk^2}2 - \frac{n\,k}2,\ \omega_{57}= -\frac{n^4}2 + \frac{5n^2}2 + 
\lfloor{\frac{n^2}2}\rfloor - 2n,
$$
$$
\omega_{58} = -8n^4 + 10n^2 + \lfloor{2n^2}\rfloor + 4n,\ \omega_{59} = nr - (n-2)d,
$$
$$
\omega_{60} = \rank \g-\dim \g.
$$


\section{Acknowledgements}
We would like to thank Fran Burstall and Oskar Riedler for useful discussions related to the content of Section \ref{section-Representation-Theory} of this paper.
\smallskip

ChatGPT (OpenAI) was used to assist with literature searches and the verification of mathematical calculations. These things were independently reviewed by the authors, who take full responsibility for the content of the manuscript.


\end{document}